\documentclass[10pt,reqno]{amsart}
\usepackage{amsmath,amssymb,amsthm}
\author[H.~Kawanoue]{%
Hiraku Kawanoue
} 
\author[K.~Kobayashi]{%
Kurumi Kobayashi
} 

\address{
College of Science and Engineering, Chubu University
\newline 
Matsumoto-cho, Kasugai-shi, 
Aichi 487-8501, JAPAN
}

\title{On the Extended Catalan and Shi Arrangements 
of Type $B_\ell$ and $C_\ell$}
\newcommand{\ds}{\displaystyle}
\newcommand{\bZ}{\mathbb{Z}}
\newcommand{\bC}{\mathbb{C}}

\newcommand{\cA}{\mathcal{A}}
\newcommand{\6}{\partial}

\newcommand{\cat}{\operatorname{Cat}}
\newcommand{\shi}{\operatorname{Shi}}

\theoremstyle{plain}
\newtheorem{thm}{Theorem}
\newtheorem{lem}[thm]{Lemma}
\newtheorem{cor}[thm]{Corollary}
\newtheorem{prop}[thm]{Proposition}
\theoremstyle{remark}
\newtheorem{rem}[thm]{Remark}
\usepackage{version,graphics,url,txfonts,times,bm,color}
\numberwithin{equation}{section}



\begin{document}
\begin{abstract}
We give explicit formulas for bases of the modules
of logarithmic derivations of the coning of the
extended Catalan and Shi arrangements of types
$B_\ell$ and $C_\ell$.
Our construction is based on discrete primitives
and Newton interpolation.
We obtain an explicit transition matrix expressing
the Shi basis in terms of a Catalan basis of
lower multiplicity.
In type $B_\ell$, our formulas recover the bases
of Kawanoue and Wang up to constant multiples
and yield non-recursive expressions for
Wang's derivations.
\end{abstract}

\maketitle

\begin{section}{Introduction}
A hyperplane arrangement is a finite collection 
$\cA=\{H_i\mid i\}$ of affine hyperplanes 
in $\bC^\ell$.  Let $S=\bC[x_1,\dotsc,x_\ell]$ be the coordinate ring of 
$\bC^\ell$.  We denote the partial derivative with respect to $x_i$ 
by $\6_{x_i}$ and denote a defining 
equation of a hyperplane $H$ by $\alpha_{H}$.
An arrangement is called \emph{central} if every hyperplane $H\in\cA$ contains 
the origin of $\bC^\ell$.  

For a central arrangement $\cA$, we define 
its module of logarithmic derivations as 
$$\operatorname{D}(\cA)=
\left\{\6\in\Omega
\mid \6\alpha_H\in\alpha_HS\quad 
(H\in\cA)\right\}\subset\Omega=\bigoplus_{i=1}^\ell S\6_{x_i}.$$
A central arrangement $\cA$ is called free if its module of logarithmic derivations 
$\operatorname{D}(\cA)$ is a free $S$-module.
The relation between freeness and combinatorics is one of the 
most interesting aspects in the theory of hyperplane arrangements.

The main objects of this article are the extended
Catalan and Shi arrangements, which are finite
truncations of the affine Weyl arrangement
associated with a root system.
Given an affine arrangement $\mathcal A$ in
$\mathbb C^\ell$, its \emph{coning} $c\!\,\cA$ is the
central arrangement in $\mathbb C^{\ell+1}$
obtained by homogenizing the defining equations
of the hyperplanes in $\mathcal A$ and adjoining
the hyperplane at infinity.
Edelman and Reiner \cite{ER96} conjectured that
the conings of the extended Catalan and Shi
arrangements are free.
Yoshinaga \cite{Yoshinaga04} proved this conjecture
for all crystallographic root systems.
However, the explicit descriptions of 
their modules of logarithmic derivations are not fully understood yet. 

For $m=1$, explicit bases for the Shi arrangements
of classical types were constructed in
\cite{ST12,GPT12,Suyama15}.
For arbitrary $m$, explicit bases for both arrangements
were obtained in type $A_2$ \cite{AS18}
and subsequently in type $A_\ell$ \cite{SY21}.
In type $B_\ell$, Kawanoue \cite{Kawanoue26}
extended and proved the conjecture of Feigin,
Wang and Yoshinaga \cite{FWY25} for the Catalan case,
and Wang \cite{Wang26} treated the Shi case.
The Catalan case of type $D_\ell$ was treated
in \cite{GWW26}.
Recently, Suyama \cite{Suyama26} obtained uniform
operator formulas for both arrangements
for all irreducible crystallographic root systems.

\medskip

In this paper, we give a unified construction of
explicit bases in types $B_\ell$ and $C_\ell$
using discrete primitives and Newton interpolation.
While Suyama's construction uses difference operators
and corrected reflections, our approach yields
closed formulas for the coefficients of the basis
derivations in terms of symmetric polynomials.
A distinctive feature of our construction is that
the Shi basis for parameter $m$ is expressed in terms
of the Catalan basis for parameter $m-1$ by an explicit
polynomial matrix.
In type $B_\ell$, we recover the bases of Kawanoue
\cite{Kawanoue26} and Wang \cite{Wang26} up to constant
multiples, thereby obtaining non-recursive formulas
for Wang's derivations.

\bigskip

We work over the field  $\mathbb C$ of complex numbers.
We use the Pochhammer symbol $(a)_b=\prod_{i=0}^{b-1}(a+i)$ 
and $(a)_{-b}=1/(a-b)_b$ for an integer $b\in\bZ_{\geq0}$. 
We also denote $P(c,d)=(c-d)_{2d+1}$ for a half-integer 
$d\in\frac12\bZ$.

\medskip

Let $\ell\in\bZ_{>0}$ and $m\in\bZ_{\geq0}$.  
For the extended Shi arrangements,  we assume $m\geq1$.
The extended Catalan (resp.~Shi) arrangements $\cat(T_\ell,m)$ 
(resp.~$\shi(T_\ell,m)$ ) of type $T_\ell$ ($T=B,C$) 
are hyperplane arrangements in $\bC^\ell$ 
defined by the following equations.
\begin{equation*}
\begin{split}
\cat(B_\ell,m):\quad&
\Psi_{\ell,m}^B=\prod_{1\leq a\leq \ell}
P(x_a,m)
\prod_{1\leq b<c\leq \ell}
P(x_b+x_c,m)
P(x_b-x_c,m)
=0,
\\ 
\cat(C_\ell,m):\quad&
\Psi_{\ell,m}^C=\prod_{1\leq a\leq \ell}
P(2x_a,m)
\prod_{1\leq b<c\leq \ell}
P(x_b+x_c,m)
P(x_b-x_c,m)
=0,
\\
\shi(B_\ell,m):\quad&
\Phi_{\ell,m}^B=
\Psi_{\ell,m-1}^B
\prod_{1\leq a\leq \ell}
(x_a-m)
\prod_{1\leq b<c\leq \ell}
(x_b+x_c-m)
(x_b-x_c-m)
=0,
\\
\shi(C_\ell,m):\quad&
\Phi_{\ell,m}^C=
\Psi_{\ell,m-1}^C
\prod_{1\leq a\leq \ell}
(2x_a-m)
\prod_{1\leq b<c\leq \ell}
(x_b+x_c-m)
(x_b-x_c-m)
=0.
\end{split}
\end{equation*}
The defining equations of the coning 
$c\!\,\cat(T_\ell,m)$ in $\bC^{\ell+1}$ 
and 
$c\!\,\shi(T_\ell,m)$ in $\bC^{\ell+1}$ 
are given by
$z\widetilde{\Psi}_{\ell,m}^T=0$ and 
$z\widetilde{\Phi}_{\ell,m}^T=0$ 
respectively, where $\widetilde{\ }$ means 
homogenization of a polynomial by 
supplying a new variable $z$.

\medskip

The explicit basis construction of $\operatorname{D}(c\cat(T_\ell,m))$ 
is given by Proposition \ref{ExplicitCat} and Theorem \ref{CatT}, 
while that of $\operatorname{D}(c\shi(T_\ell,m))$ 
is given by 
Theorem \ref{ShiT} 
and 
Proposition \ref{ExplicitShi}.
To prove that these derivations form a basis, 
we use Saito's criterion stated below.
\begin{thm}[Saito's criterion, \cite{Saito80}]\label{SaitoCr}
Let $\cA\subset\bC^\ell$ be a central arrangement defined by 
$F:=\prod_{H \in \cA} \alpha_H$, where 
$\alpha_H$ is a defining linear form for a hyperplane $H$.  
The homogeneous derivations $\theta_1,\dotsc,\theta_\ell 
\in \operatorname{D}(\cA)$ 
form a basis for $\operatorname{D}(\cA)$ if and only if 
$\left|
\left[
\theta_j(x_i)
\right]\right|
=cF$ for some $c \in \bC^\times$. In particular, 
$\sum_{i=1}^\ell  \deg \theta_i=|\cA|=\deg F$.
\end{thm}

\end{section}
\begin{section}{The extended Catalan arrangements of type $B_\ell$ and $C_\ell$}
\begin{subsection}{Definition of $\bm{H^T_{q,m,u}}$.}
Denote 
$\bm{w}=(w_0,\dotsc,w_q)$.  We set 
$\kappa_B=\dfrac{m+1}2$, $\kappa_C=0$ and 
\begin{equation*}
K^T_{q,m,u}(t;\bm w)
=t\,
\frac{P(t,u+\kappa_T-1)}{P\left(t,\kappa_T-\frac12\right)}
\prod_{i=0}^{q}
P\left(w_i-t,\frac{m-1}{2}\right)
P\left(w_i+t,\frac{m-1}{2}\right)
\quad(
q,m,u\in\bZ_{\geq0}
)
\end{equation*}
for $T=B,C$. 
We define the \emph{central difference} of $F(t)$ by 
$\Delta_c(F)(t)=F(t+1/2)-F(t-1/2)$. 
\begin{lem}
Let $f(t)\in \bC(t)[\bm{w}]$
be an even rational function in $t$ which has 
only simple poles at points in $\dfrac12\bZ$.
Then, there 
exists a unique odd function $\varphi(t)\in\bC(t)[\bm{w}]$ satisfying 
$\Delta_c(\varphi)=f$.
We call $\varphi$ the \emph{discrete primitive} of $f$ and 
denote it by $(\Delta_c^{-1}f)$.
\end{lem}
\begin{proof}
First we show the existence of an odd function $\varphi=\Delta_c^{-1}f$.  
Consider the partial fraction decomposition of $f$.  Then, 
the assumptions on $f$ imply that $f$ has the form 
$$f(t)=P(t)+\sum_{i}\dfrac{a_i}{t^2-b_i^2},$$
where $P(t)$ is an even polynomial and all $2b_i\in\bZ_{>0}$.
For the polynomial part, observe that 
$$
(2n+1)t^{2n}-\Delta_c(t^{2n+1})
=-\sum_{k=1}^n\binom{2n+1}{2k+1}\dfrac{t^{2n-2k}}{4^k}
$$
which is even with degree smaller than $2n$. 
Thus we can construct the odd discrete primitive of 
$P(t)$ by induction on $\deg P(t)$.  
For the fractional part, observe that 
$$
\dfrac{-2b_i}{t^2-b_i^2}
=\sum_{k=0}^{2b_i-1}
\left(
\dfrac{1}{t+b_i-k}-\dfrac{1}{t+b_i-k-1}
\right)
=\sum_{k=0}^{2b_i-1}
\Delta_c\left(\dfrac{1}{t+b_i-k-1/2}\right).
$$
Thus it is easy to see that 
$\ds \Delta_c^{-1}\left(
\dfrac{a_i}{t^2-b_i^2}\right)=
\dfrac{a_i}{b_i}
\sum_{k=0}^{2b_i-1}
\left(\dfrac{-1/2}{t-k+(2b_i-1)/2}\right)$, 
which is odd in $t$.

Next we show the uniqueness of $\varphi$.  Assume that 
both $\varphi_1$ and $\varphi_2$
satisfy the conditions for $\varphi$.  Then it follows that 
$(\varphi_1-\varphi_2)(t+1/2)=(\varphi_1-\varphi_2)(t-1/2)$.  
As $\varphi_1-\varphi_2$ is rational and periodic, 
it must be a constant in $t$. 
Since $\varphi_1-\varphi_2$ is a constant and an odd 
function, $\varphi_1-\varphi_2=0$. 
\end{proof}
We define 
$F^T_{q,m,u}(t;\bm w)$ and 
$H^T_{q,m,u}(x;\bm y)$ for $T=B,C$ by the formulas 
$$
F^T_{q,m,u}(t;\bm w)
=\Delta_c^{-1}\left(K^T_{q,m,u}(t;\bm w)\right),
\quad
H^T_{q,m,u}(x;\bm y)
=F^T_{q,m,u}\left(x-\frac{m}2;x,\bm y\right).
$$
Note that $F^T_{q,m,u}(t;\bm w)$ is odd in $t$, 
even in $w_i$ $(0\leq i\leq q)$ 
and symmetric in $w_0,\dotsc,w_q$.  
\end{subsection}

\begin{subsection}{Properties of $\bm{H^T_{q,m,u}}$.}
Let $\mathcal Z=(Z_1,\dotsc,Z_N)$, 
$\bm\nu=(\nu_0,\nu_1,\dotsc)$.  
We define $\mathsf e_n$ as 
\begin{equation*}
\mathsf e_n
(\mathcal Z\mid \bm\nu)
=\sum_{1\le i_1<\cdots<i_n\le N}\prod_{r=1}^{n}(Z_{i_r}-\nu_{i_r-r})
\qquad(0\leq n\leq N).
\end{equation*}
We set 
$\mathsf e_0(\mathcal Z\mid \bm\nu)=1$ and 
$\mathsf e_n(\mathcal Z\mid \bm\nu)=0$ for 
$n<0$ or $n>N$. 
These polynomials are sometimes called
\emph{factorial elementary symmetric polynomials}.
They are characterized by the following formula.
\begin{lem}\label{FracSymm}
The function $\mathsf e_n(\mathcal Z\mid \bm\nu)$ 
is symmetric in $\mathcal Z$ and satisfies the following formula.
$$
\prod_{\zeta\in\mathcal Z}(\zeta-t)
=\sum_{s=0}^{N}
\mathsf e_{N-s}(\mathcal Z\mid\boldsymbol\nu)
\prod_{j=0}^{s-1}(\nu_j-t).
$$
In other words, the polynomials $\mathsf e_n$
are the coefficients in the Newton interpolation formula.
\end{lem}
\begin{proof}
We abbreviate $\mathcal Z'=(Z_1,\dotsc,Z_{N-1})$ and 
$B_k=\prod_{j=0}^{k}(\nu_j-t)$.  
We prove by induction on $N$.  
The case $N=0$ is clear.  For $N\geq1$, 
applying the induction hypothesis, we obtain 
\begin{equation*}
\begin{split}
&\prod_{\zeta\in\mathcal Z}(\zeta-t)
=(Z_N-t)\prod_{\zeta\in\mathcal Z'}(\zeta-t)
= (Z_N-t)
\sum_{s=0}^{N-1}
\mathsf e_{N-s-1}(\mathcal Z'\mid\boldsymbol\nu)
\,B_{s-1}
\\
&\quad
= 
\sum_{s=0}^{N}
\left\{
(Z_N-\nu_s)
\mathsf e_{N-s-1}(\mathcal Z'\mid\boldsymbol\nu)
+
\mathsf e_{N-s}(\mathcal Z'\mid\boldsymbol\nu)
\right\}
\,B_{s-1}
 = \sum_{s=0}^{N}
\mathsf e_{N-s}(\mathcal Z\mid\boldsymbol\nu)
\,B_{s-1}.
\end{split} 
\end{equation*}
This verifies the asserted equation, and 
the symmetry in $\mathcal Z$ is immediate from it. 
\end{proof}
The following proposition gives the explicit description of 
$H_{q,m,u}^T(x;\bm y)$ for $T=B,C$. 
\begin{prop}\label{ExplicitCat}
For $T=B,C$, define 
$\mathcal Y$, 
$\bm{\lambda}^T$ and $N$ 
as follows. 
\begin{equation*}
\mathcal Y
=\left(
\left(y_i+j-\frac{m-1}{2}\right)^2
\right)_{
\substack{
1\le i\le q,
\\ 
0\le j<m
}
},
\ 
\bm\lambda^{T}=
\left(
 \left(u+j+\kappa_T\right)^2
\right)
_{j=0,1,2,\cdots},
\ 
N=qm.
\end{equation*}
Then, the following formula holds.
\begin{equation*}
\begin{split}
H_{q,m,u}^T(x;\bm y)&=\sum_{s=0}^{N}(-1)^s
\mathsf e_{N-s}(\mathcal Y\mid\boldsymbol\lambda^{T})
\frac{
P(x,\frac{m}2-\kappa_T)
P(x,u+s+\frac{m-1}2+\kappa_T)
}
{2(m+1)\binom{m+u+s+\frac12}{m+1}}.
\end{split}
\end{equation*}
\end{prop}
\begin{proof}
All identities involving quotients in this proof
are understood as identities of rational functions.
We repeatedly use the following formula.
\begin{equation*}\label{PfSa}
\sum_{j=0}^{m}
\frac{(-m)_j(\alpha)_j(\beta)_j}
{j!\,(\gamma)_j(1+\alpha+\beta-\gamma-m)_j}
=\frac{(\gamma-\alpha)_m(\gamma-\beta)_m}
{(\gamma)_m(\gamma-\alpha-\beta)_m}
\quad(\text{Pfaff-Saalsch\"utz identity}).
\end{equation*}
Denote 
$\bm{y}=(y_1,\dotsc,y_q)$.  Observe that 
\begin{equation*}
\begin{split}
\prod_{i=1}^{q}
P\left(y_i-t,\frac{m-1}{2}\right)
P\left(y_i+t,\frac{m-1}{2}\right)
=\prod_{\zeta\in\mathcal Y}(\zeta-t^2)
=
\sum_{s=0}^{N}
\mathsf e_{N-s}(\mathcal Y\mid\boldsymbol\lambda^T)
\prod_{j=0}^{s-1}(\lambda^T_j-t^2),
\end{split} 
\end{equation*}
where the last equality follows from Lemma \ref{FracSymm}.
Denote $v=u+s$.  Then we have 
\begin{equation*}
\begin{split}
K^T_{q,m,u}(t;x,\bm y)
&=\sum_{s=0}^{N}(-1)^s
\mathsf e_{N-s}(\mathcal Y\mid\boldsymbol\lambda^T)
\Lambda_{m,u}^T(t;s),
\\
\Lambda_{m,u}^T(t;s)
&=
P\left(x-t,\frac{m-1}{2}\right)P\left(x+t,\frac{m-1}{2}\right)
\frac{t\,P\left(t,v+\kappa_T-1\right)
}{
P\left(t,\kappa_T-\frac12\right)
}.
\end{split} 
\end{equation*}
We construct the discrete integral of $\Lambda_{m,u}^T(t;s)$.  Set 
\begin{equation*}
\begin{split}
G^T(t)
&=
\sum_{j=0}^{m}
\frac{(-1)^j\binom mj}{2v+2j+1}
\prod_{r=j+1}^{m}\left\{x^2-\left(
v+r-\frac{m+1}2+\kappa_T\right)^2\right\}
\frac{
P\left(t,v+j+\kappa_T-\frac12\right)
}{
P\left(t,\kappa_T-1\right)
},
\end{split} 
\end{equation*}

Then it follows that 
\begin{equation*}
\begin{split}
\Delta_c(G^T(t))
&=
\sum_{j=0}^{m}(-1)^j\binom mj
\prod_{r=j+1}^{m}
\left\{x^2-\left(v+r-\frac{m+1}{2}+\kappa_T\right)^2\right\}
\frac{
tP(t,v+j+\kappa_T-1)
}{
P\left(t,\kappa_T-\frac12\right)
}
\\
&\overset{(\ast)}=
P\left(x-t,\frac{m-1}2\right)
P\left(x+t,\frac{m-1}2\right)
\frac{t(t-v-\kappa_T+1)_{2v+2\kappa_T-1}}{
\left(t-\kappa_T+\frac12\right)_{2\kappa_T}
}
=\Lambda_{m,u}^T(t;s),
\end{split} 
\end{equation*}
where the equality $(\ast)$ follows from 
the Pfaff-Saalsch\"utz identity with the parameters 
$$(\alpha,\beta,\gamma)=\left(v-t+\kappa_T, 
v+t+\kappa_T, v+x+\kappa_T-\frac{m-1}2\right).$$
It is clear by definition that $G^T(t)$ is odd in $t$, which 
implies that 
$G^T(t)=\Delta_c^{-1}(\Lambda_{m,u}^T(t;s))$.

Now we evaluate $G^T(x-m/2)$.  We obtain 
\begin{equation*}
\begin{split}
G^T\left(x-\frac{m}2\right)
&=
\frac{P(x,v+\kappa_T+\frac{m-1}2)
P(x-v-\kappa_T,\frac{m-1}2)}{
(2v+1)P(x-\frac{m}2,\kappa_T-1)
}
\sum_{j=0}^{m}\frac{(-m)_j(v+\frac12)_j
(v-x+\frac{m+1}2+\kappa_T)_j
}
{j!\,(v+\frac32)_j
(v-x-\frac{m-1}2+\kappa_T)_j
}
\\
&\overset{(\dagger)}=
\frac{P\left(x,\frac{m}2-\kappa_T\right)
P\left(x,v+\kappa_T+\frac{m-1}{2}\right)
}{2(m+1)\binom{m+v+\frac12}{m+1}}
,
\end{split}
\end{equation*}
where the equality $(\dagger)$ follows from 
the Pfaff-Saalsch\"utz identity with the parameters 
$$
(\alpha,\beta,\gamma)=
\left(v+\dfrac12, v-x+\dfrac{m+1}2+\kappa_T, v+\dfrac32\right)
$$
Since $H^T_{q,m,u}=\Delta_c^{-1}(K^T_{q,m,u})|_{t=x-\frac{m}2}$, 
this proves the asserted formula.
\end{proof}
\begin{cor}
$H_{q,m,u}^T(x;\bm y)$ is a polynomial in $x$, $\bm y$, 
odd in $x$, even in $y_i$ $(1\leq i\leq q)$ 
and symmetric in $y_1,\dotsc,y_q$. 
\end{cor}

The following property is essential for the 
construction of a basis of $\operatorname{D}(c\cat(T_\ell,m))$. 
\begin{prop}\label{x+y_1}
For $q\in\bZ_{>0}$, $m,u\in\bZ_{\geq0}$ and $T=B,C$, we have 
$$
P(x\pm y_1,m)\mid
H^T_{q,m,u}(x;y_1,\ldots,y_q)
\pm H^T_{q,m,u}(y_1;x,y_2,\ldots,y_q),
$$
where the signs are taken consistently.
\end{prop}
\begin{proof}
Let $k\in\bZ_{\geq0}$ with $k\leq m$ and denote 
$\bm{y}'=(y_2,\dotsc,y_q)$, $\alpha=k-x$.  
Observe that 
\begin{equation*}
\begin{split}
&
H^T_{q,m,u}(x;\alpha,\bm{y}')+H^T_{q,m,u}(\alpha;x,\bm{y}')
=F^T_{q,m,u}\left(x-\frac{m}2;x,\alpha,\bm{y}'\right)
+F^T_{q,m,u}\left(\alpha-\frac{m}2;\alpha,x,\bm{y}'\right)
\\
&=
F^T_{q,m,u}\left(x-\frac{m}2;x,\alpha,\bm{y}'\right)
-F^T_{q,m,u}\left(x+\frac{m}2-k;x,\alpha,\bm{y}'\right)
\\
&=
\sum_{i=1}^{m-k}\left(
F^T_{q,m,u}\left(x-\frac{m}2+i-1;x,\alpha,\bm{y}'\right)
-
F^T_{q,m,u}\left(x-\frac{m}2+i;x,\alpha,\bm{y}'\right)
\right)\\
&=-
\sum_{i=0}^{m-1-k}
\mathcal K^T_{q,m,u}\left(x-\dfrac{m-1}2+i;x,\alpha,\bm{y}'\right)
=0,
\end{split} 
\end{equation*}
where the last equality follows from the fact that 
$\left(x-t-\frac{m-1}{2}\right)_m\mid K^T_{q,m,u}(t;x,y_1,\bm{y}')$.
It follows that 
$(y_1+x-m)_{m+1}\mid (H^T_{q,m,u}(x;y_1,\bm{y}')+H^T_{q,m,u}(y_1;x,\bm{y}'))$. 
As $H^T_{q,m,u}(x;y_1,\bm{y}')$ is odd in $x$ and even in $y_1$, we also see that 
$(-y_1-x-m)_{m+1}\mid -(H^T_{q,m,u}(x;y_1,\bm{y}')+H^T_{q,m,u}(y_1;x,\bm{y}'))$. 
Combining them, we conclude that 
$$P(x+y_1,m)\mid (H^T_{q,m,u}(x;y_1,\bm{y}')+H^T_{q,m,u}(y_1;x,\bm{y}')).$$
Now it is an easy consequence from the above relation that 
$$
P(x-y_1,m)\mid
(H^T_{q,m,u}(x;-y_1,\bm{y}')+H^T_{q,m,u}(-y_1;x,\bm{y}'))
=
(H^T_{q,m,u}(x;y_1,\bm{y}')-H^T_{q,m,u}(y_1;x,\bm{y}')),
$$
which completes the proof. 
\end{proof}
\end{subsection}
\begin{subsection}{Construction of a basis for the Catalan case.}
Denote $\widetilde{S}=S[z]$ and 
$\widetilde{\Omega}=\widetilde{S}\partial_{z}\oplus
\bigoplus_{i=1}^\ell\widetilde{S}\partial_{x_i}$.
We define 
$\delta_E, \delta_{\ell,m,u}^T\in \widetilde{\Omega}$ 
($0\leq u<\ell$) as 
\begin{equation*}
\delta_E=z\partial_z+\sum_{i=1}^\ell x_i\partial_{x_i},
\quad
\delta_{\ell,m,u}^T=
\sum_{i=1}^\ell 
\widetilde{H}_{\ell-1,m,u}^{T}
(x_i;x_1,\ldots,\widehat{x_i},\ldots,x_\ell)
\partial_{x_i}
\qquad
(0\leq u<\ell).
\end{equation*}
Note that $\widetilde{H}_{\ell-1,m,u}^{T}$ is the homogenization of 
$H^T_{\ell-1,m,u}$ with degree 
$$2((\ell-1)m-s)+(m-2\kappa_T+1)+(2u+2s+2\kappa_T+m)=2m\ell+2u+1,$$
where the $s$ in the equation above is that in Proposition \ref{ExplicitCat}.
\begin{thm}\label{CatT}
$\ds \{\delta_E\}\cup\left\{
\delta_{\ell,m,u}^T\mid 0\leq u<\ell\right\}$
gives a basis of $\operatorname{D}(c\cat(T_\ell,m))$ for $T=B,C$.
\end{thm}
\begin{proof}
First we show that 
$\{\delta_E\}\cup\left\{\delta_{\ell,m,u}^T\mid 0\leq u<\ell\right\}\subset
\operatorname{D}(c\cat(T_\ell,m))$.  It is clear that 
$\delta_E\in \operatorname{D}(c\cat(T_\ell,m))$ by definition.  
By Proposition \ref{ExplicitCat}, we see that 
$$
P(x,m)
\,\Bigm|\,
H_{q,m,u}^B(x,\bm{y}),
\quad
P(2x,m)
\,\Bigm|\,
 P\left(x,\frac m2\right)
 P\left(x,\frac{m-1}{2}\right)
\,\Bigm|\,
H_{q,m,u}^C(x,\bm{y}).
$$
By these relations and the definition of $\delta_{\ell,m,u}^T$, it is clear that 
$$
(x_i-tz)\mid \delta_{\ell,m,u}^B(x_i-tz),\quad 
(2x_i-tz)\mid \delta_{\ell,m,u}^C(2x_i-tz)\quad 
(0\leq u<\ell,\ -m\leq t\leq m).
$$
By Proposition \ref{x+y_1} and the symmetry of $\bm{y}$ in 
$H_{\ell-1,m,u}^T(x;\bm{y})$, we see that 
$$
P(x_i\pm x_j,m)\,\Bigm|\,\left(
H_{\ell-1,m,u}^{T}
(x_i;x_1,\ldots,\widehat{x_i},\ldots,x_\ell)
\pm
H_{\ell-1,m,u}^{T}
(x_j;x_1,\ldots,\widehat{x_j},\ldots,x_\ell)
\right)
\quad(i\neq j),$$
where the signs are taken consistently. It implies that 
$$
(x_i\pm x_j-tz)\mid \delta_{\ell,m,u}^T(x_i \pm x_j)
\quad 
(i\neq j,\ 0\leq u<\ell,\ -m\leq t\leq m,\ T=B,C).
$$
These observations verify that 
$\delta_{\ell,m,u}^T\in \operatorname{D}(c\cat(T_\ell,m))$.  

\medskip

Next we set the Saito matrix $M^T$  and its submatrix $N^T$ ($T=B,C$) by 
$$M^T
=
\begin{bmatrix}
\delta_{\ell,m,0}^T(x_1) & \dotsm &  \delta_{\ell,m,\ell-1}^T(x_1) & \delta_E(x_1) 
\\
\vdots & &  \vdots & \vdots
\\
\delta_{\ell,m,0}^T(x_\ell) & \dotsm &  \delta_{\ell,m,\ell-1}^T(x_\ell) & \delta_E(x_\ell) 
\\[0.3em]
\delta_{\ell,m,0}^T(z) & \dotsm &  \delta_{\ell,m,\ell-1}^T(z) & \delta_E(z) 
\end{bmatrix}
=
\begin{bmatrix}
 &  &   & x_1
\\
 & N^T &   & \vdots
\\
 &  &   & x_\ell
\\
0 & \dotsm &  0 & z
\end{bmatrix}.
$$
Since $\delta_E$ and $\delta_{\ell,m,u}^T$'s belong to 
$\operatorname{D}(c\cat(T_\ell,m))$, 
we see that $| M^T|=z | N^T|$ is divisible by $z\widetilde{\Psi}_{\ell,m}^T$. 
Since $\deg\delta_{\ell,m,u}^T\leq \deg \widetilde{H}_{\ell-1,m,u}^T
=2m\ell+2u+1$, we see that 
$$
\deg | N^T|\leq \sum_{u=0}^{\ell-1}(2m\ell+2u+1)=(2m+1)\ell^2
=\ell(2m+1)+\binom{\ell}2\cdot2(2m+1)=\deg \widetilde{\Psi}^T_{\ell,m}.$$
It follows that $|N^T|\in\bC\widetilde{\Psi}^T_{\ell,m}$. 
By Saito's criterion, we have only to show that $|N^T|\neq0$. 
For a polynomial $f$, we denote by 
${\tt l\!t}(f)$ the highest degree homogeneous part of $f$.  
For polynomials $f$ and $g\neq0$, we define 
${\tt l\!t}(f/g)={\tt l\!t}(f)/{\tt l\!t}(g)$.  Then we have 
$$
{\tt l\!t}\left(
K^T_{q,m,u}(t;\bm w)\right)
=t^{1+(2u+2\kappa_T-1)-(2\kappa_T)}
\prod_{i=0}^{q}(w_i-t)^{m}(w_i+t)^{m}
=t^{2u}\prod_{i=0}^{q}(w_i^2-t^2)^{m}.
$$
Denote 
$F=F^T_{q,m,u}$, $d=\deg F$ and $F_d={\tt l\!t}(F)$.
Since $F$ is odd in $t$, 
$F_d$ is also
odd in $t$, and hence $\partial_t F_d\neq 0$.  
It follows that 
\begin{equation}\label{diffdiff}
\partial_t\left({\tt l\!t}\left(F^T_{q,m,u}\right)\right)
={\tt l\!t}\left(\Delta_c\left(F^T_{q,m,u}\right)\right)
={\tt l\!t}\left(K^T_{q,m,u}\right).
\end{equation}
Indeed, since 
$F(\lambda t;\lambda\bm w)=\lambda^d F_d(t;\bm w)+O(\lambda^{d-1})$, 
we obtain by Taylor's formula that 
\[
(\Delta_c F)(\lambda t;\lambda\bm w)
=\lambda^{d-1}\partial_t F_d(t;\bm w)
+O(\lambda^{d-2}).
\]
Then $\partial_t F_d\neq 0$ implies 
(\ref{diffdiff}).  
Consequently, we obtain 
\begin{equation}\label{ttH}
{\tt l\!t}\left({H}_{\ell-1,m,u}^{T}(x_i;x_1,\ldots,\widehat{x_i},\ldots,x_\ell)\right)
=\int_{0}^{x_i}t^{2u}\prod_{j=1}^{\ell}(x_j^2-t^2)^{m}\,dt.
\end{equation}
It follows that 
$\{(-1)^{m\ell}\delta_{\ell,m,u}^T\,|_{z=0}\mid 0\leq u<\ell\}$ 
coincides with the 
basis of $\operatorname{D}(B_\ell,2m+ 1)$ given 
in Example 3.8 (1) of \cite{FWY25}.  
Hence $|N^T|\bigm|_{z=0}\neq0$ and consequently $|N^T|\neq0$. 
The assertion follows from Theorem \ref{SaitoCr}
for both $T=B,C$.
\end{proof}
\end{subsection}
\begin{subsection}{A multiple sum formula for the Catalan case.}
\begin{prop}\label{originalC}
For $T=B,C$, set $S_i=s_1+\cdots+s_i$ with $S_0=0$ and
$v_i^T=u+S_i+\kappa_T-(m+1)/2$ for $0\leq i\leq q$. Then
\[
H^T_{q,m,u}(x;\bm y)=\frac{P(x,\frac m2-\kappa_T)}{2(m+1)}
\sum_{0\leq s_1,\dotsc,s_q\leq m}
\frac{(-1)^{S_q}P(x,v_q^T+m)}
{\binom{m+u+S_q+\frac12}{m+1}}
\prod_{i=1}^{q}\binom m{s_i}
\frac{P(y_i,v_{i-1}^T+m)}{P(y_i,v_i^T)}.
\]
\end{prop}
\begin{proof}
Use the notation of Proposition \ref{ExplicitCat}.
For $a\in\mathbb Z_{\geq0}$, put $b=u+a+\kappa_T-(m+1)/2$.
Setting $v=u+a$ in $(\ast)$ in the proof of that proposition
and cancelling the common factor
$tP(t,v+\kappa_T-1)/P(t,\kappa_T-\frac12)$, we obtain
\begin{equation}\label{RewrRecc}
P\left(x-t,\frac{m-1}2\right)P\left(x+t,\frac{m-1}2\right)
=\sum_{j=0}^m\binom mj
\frac{P(x,b+m)}{P(x,b+j)}
\prod_{r=0}^{j-1}(\lambda_{a+r}^T-t^2).
\end{equation}
Apply \eqref{RewrRecc} successively with $x=y_i$ and $a=S_{i-1}$,
writing $s_i$ for the summation index at step $i$.
At this step $b=v_{i-1}^T$ and $b+s_i=v_i^T$. Since
\[
\prod_{i=1}^q\prod_{r=0}^{s_i-1}
(\lambda_{S_{i-1}+r}^T-t^2)
=\prod_{r=0}^{S_q-1}(\lambda_r^T-t^2),
\]
comparison of the Newton coefficients of
$\prod_{\zeta\in\mathcal Y}(\zeta-t^2)$ by Lemma \ref{FracSymm} gives
\[
\mathsf e_{qm-s}(\mathcal Y\mid\bm\lambda^T)
=\sum_{\substack{0\leq s_1,\dotsc,s_q\leq m\\S_q=s}}
\prod_{i=1}^q\binom m{s_i}
\frac{P(y_i,v_{i-1}^T+m)}{P(y_i,v_i^T)}.
\]
Substituting this into Proposition \ref{ExplicitCat} and noting that
$v_q^T+m=u+S_q+\kappa_T+(m-1)/2$ proves the formula.
\end{proof}

\begin{rem}
For $T=B$, we have $v_i^B=u+S_i$ and $P(x,-1/2)=1$.
Thus, by Proposition \ref{originalC} and homogenization,
the polynomial $h_{q,m,u}$ and the derivation
$\delta^{\mathrm{old}}_{\ell,m,u}$ introduced in Kawanoue
\cite{Kawanoue26} are 
$H^B_{q,m,u}(x;\bm y)$
and 
$\delta^B_{\ell,m,u}$
multiplied by $2(m+1)$, respectively ($0\leq u<\ell$). 
The Euler derivation is common to both bases.
For $T=B,C$, Theorem \ref{CatT} shows that the Catalan derivations
of degree $2m\ell+1$ annihilating $z$ form a one-dimensional space.
Thus $\delta_{\ell,m,0}^T$ is proportional to Suyama's
corresponding generator introduced in Theorem 4.4 of \cite{Suyama26}.
\end{rem}
\end{subsection}
\end{section}

\begin{section}{The extended Shi arrangements of type $B_\ell$ and $C_\ell$}
We construct a basis of ${\operatorname{D}(c\shi(T_\ell,m))}$ 
in terms of the basis of 
${\operatorname{D}(c\cat(T_\ell,m-1))}$.  

\begin{subsection}{Definition of $\bm{L^T_{\ell,m,i,j}}$.}
First we introduce polynomials $L^T_{\ell,m,i,j}(\bm{x})$, 
which will play an important role in constructing 
a basis of $\operatorname{D}(c\shi(T_\ell,m))$. 

\medskip

For $1\leq j\leq \ell$, let $\mathcal V_j$ be a $(2\ell-1)$-element set
defined by 
$$
\mathcal V_j=
\{x_h\mid 1\leq h\leq \ell\}
\sqcup
\{m-x_h\mid 1\leq h<j\}
\sqcup
\{-x_h\mid j<h\leq \ell\}.
$$
We set $\eta_B=\dfrac{m}2$, $\eta_C=0$, and 
an infinite sequence $\bm{\mu}^T$ for $T=B,C$ by the formula 
$$
\bm{\mu}^T=\left(
\frac{m}2+(-1)^j\left({\eta_T}+\left\lceil \frac{j}2\right\rceil\right)
 \right)_{j=0,1,\dotsc}
\qquad(T=B,C).
$$

\bigskip

We define $\ell\times \ell$ matrices 
${\mathcal A}^T_{\ell,m}$, 
${\mathcal C}^T_{\ell,m}$, 
${\mathcal S}^T_{\ell,m}$
and polynomials $L_{\ell,m,i,j}^{T}$ as 
\begin{equation*}
\begin{split}
{\mathcal A}^T_{\ell,m}&=
\left[\,
\mathsf e_{2\ell-2i+1}(\mathcal V_j\mid\bm{\mu}^T)
\,\right]_{\substack{1\leq i\leq \ell \\ 1\leq j\leq \ell}},
\\
{\mathcal C}^T_{\ell,m}&=
\left[\,
H_{\ell-1,m,j-1}^{T}
(x_i;x_1,\ldots,\widehat{x_i},\ldots,x_\ell)
\,\right]_{\substack{1\leq i\leq \ell \\ 1\leq j\leq \ell}},
\\
{\mathcal S}^T_{\ell,m}&
={\mathcal C}^T_{\ell,m-1}{\mathcal A}^T_{\ell,m}
=\left[\,
L_{\ell,m,i,j}^{T}
(x_1,\ldots,x_\ell)
\,\right]_{\substack{1\leq i\leq \ell \\ 1\leq j\leq \ell}},
\end{split}
\end{equation*}

\end{subsection}
\begin{subsection}{Properties of $\bm{L^T_{\ell,m,i,j}}$.}\label{propertyL}
Set 
$\ds Q_j(t)=\prod_{v\in\mathcal V_j}\left(v-t-\frac{m}2\right)$ 
and
\begin{equation*}
R_j^T\left(t\right)
=\sum_{i=1}^{\ell}
\frac{P(t,\eta_T+i-2)}{P(t,\eta_T-1)}
\left({\mathcal A}^T_{\ell,m}\right)_{i,j},
\quad
J_j^T(t;\bm x)
=\Delta_c^{-1}\left(
R_j^T(t)K_{\ell-1,m-1,0}^T(t;\bm x)\right).
\end{equation*}
\begin{lem}\label{CharL}
For $1\leq i,j\leq \ell$, the following holds.
$$
{\rm(1)}\ \ 
2tR_j^T(t)=
(t+\eta_T)Q_j(t)-(-t+\eta_T)Q_j(-t).
\quad
{\rm(2)}\ \ 
L_{\ell,m,i,j}^T(\bm{x})=
J_j^T\left(x_i-\dfrac{m-1}2;\bm x\right).
$$
\end{lem}
\begin{proof}
\noindent(1)\quad
Denote the odd part of $(t+\eta_T)Q_j(t)$ in $t$ by $U_1$.  
By Lemma \ref{FracSymm}, we have 
$$
Q_j\left(t\right)
=\sum_{s=0}^{2\ell-1}
\mathsf e_{2\ell-s-1}(\mathcal V_j\mid\bm{\mu}^T)
N_{s}\left(\bm\mu^T,t+\frac{m}2\right)
\qquad
(1\leq j\leq \ell), 
$$
where 
$N_k(\bm\nu,t)=\prod_{r=0}^{k-1}\left(\nu_r-t\right)$.  
Observe that 
\begin{equation*}
\begin{split}
(t+\eta_T)N_{2k-1}\left(\bm\mu^T,t+\frac{m}2\right)
&
=-\prod_{r=0}^{k-1}\left(t^2-\left({\eta_T}+ r\right)^2\right),
\\
N_{2k}\left(\bm\mu^T,t+\frac{m}2\right)
&=-\left(t+{\eta_T}+k\right)N_{2k-1}\left(\bm\mu^T,t+\frac{m}2\right).
\end{split} 
\end{equation*}
It implies that only even $s$ terms in $Q_j$ contribute to 
$U_1$.  Therefore we have 
$$
U_1=\sum_{s=0}^{\ell-1}
\mathsf e_{2\ell-2s-1}(\mathcal V_j\mid\bm{\mu}^T)
t\prod_{r=0}^{s-1}\left(t^2-\left({\eta_T}+ r\right)^2\right)
=t\sum_{i=1}^{\ell}\frac{P(t,\eta_T+i-2)}{P(t,\eta_T-1)}
\left({\mathcal A}^T_{\ell,m}\right)_{i,j}
.
$$
We conclude that $U_1=t\,R_j^T(t)$, which is 
nothing but the assertion of (1). 

\medskip

\noindent(2)\quad
Since $\ds 
\dfrac{P(t,\eta_T+i-2)}{P(t,\eta_T-1)}
K_{\ell-1,m-1,0}^T(t;\bm{x})
=K_{\ell-1,m-1,i-1}^T(t;\bm x)$,
we have 
$$
R_j^T(t)K_{\ell-1,m-1,0}^T(t;\bm x)
=
\sum_{i=1}^{\ell}
K_{\ell-1,m-1,i-1}^T(t;\bm x)
(\mathcal A_{\ell,m}^T)_{i,j}. 
$$
As this is even in $t$, we can define its discrete primitive 
$J_j^T(t;\bm x)$. Observe that 
$$
J_j^T(t;\bm x)
=\Delta_c^{-1}\left(
\sum_{s=1}^{\ell}
K_{\ell-1,m-1,s-1}^T(t;\bm x)
(\mathcal A_{\ell,m}^T)_{s,j}
\right)=
\sum_{s=1}^{\ell}
F_{\ell-1,m-1,s-1}^T(t;\bm x)
(\mathcal A_{\ell,m}^T)_{s,j}.
$$
Therefore it follows that 
\begin{equation*}
J_j^T\left(x_i-\dfrac{m-1}2;\bm x\right)
=\sum_{s=1}^{\ell}
(\mathcal C_{\ell,m-1}^T)_{i,s}
(\mathcal A_{\ell,m}^T)_{s,j}
=L_{\ell,m,i,j}^T(\bm{x}).
\qedhere
\end{equation*}
\end{proof}
\begin{prop}\label{LpmL}

Let $T=B,C$ and $1\le j\le\ell$.
Then the following holds.
\begin{enumerate}
 \item 
$\ds 
\left(x_i-\frac m2-\eta_T\right)
\mid L_{\ell,m,i,j}^T(\bm x)
\qquad(1\le i\le\ell)
$
\par\vspace{0.5em}
\item
$\ds (x_r\pm x_s-m)\mid
\left(L_{\ell,m,r,j}^T(\bm x)
\pm L_{\ell,m,s,j}^T(\bm x)\right)
\qquad(1\le r<s\le\ell)$, 
\\[0.5em]
where the signs are taken consistently.
\end{enumerate}
\end{prop}
\begin{proof}
\noindent(1)\quad
Set $\ds \omega^T=x_i-\frac{m}2-\eta_T$.
Note that 
$\ds 
L_{\ell,m,i,j}^T(\bm{x})\equiv 
J_j^T\left(\eta_T+\frac12,\bm{x}\right)
\pmod{\omega^T}$ by Lemma \ref{CharL} (2). 
Since 
$\ds J_j^T\left(t,\bm{x}\right)$ is odd in $t$, we have 
$$
2J_j^T\left(\eta_T+\frac12,\bm{x}\right)=
J_j^T\left(\eta_T+\frac12,\bm{x}\right)-
J_j^T\left(-\eta_T-\frac12,\bm{x}\right)
=
\sum_{i=0}^{2\eta_T}
R_j^T(\eta_T-i)K_{\ell-1,m-1,0}^T(\eta_T-i;\bm x).
$$
For $T=B$, 
all the terms with $1\le i\le 2\eta_B-1$
vanish since
$$
P(t,\eta_B-1)\mid\left(
P\left(t,\eta_B-\frac12\right)
K_{\ell-1,m-1,0}^B(t;\bm x)
\right).
$$
For $T=C$, the sum consists of
a single term since $\eta_C=0$.
Thus, for $T=B,C$, we have 
\begin{equation*}
\begin{split}
2J_j^T\left(\eta_T+\frac12,\bm{x}\right)
&=\sum_{i\in\{0,2\eta_T\}}
R_j^T(\eta_T-i)K_{\ell-1,m-1,0}^T(\eta_T-i;\bm x)
\\
&=(1+\delta_{T,B})\,R_j^T(\eta_T)K_{\ell-1,m-1,0}^T(\eta_T;\bm x).
\end{split} 
\end{equation*}
For $T=B$, by Lemma \ref{CharL} (1), we have 
$R_j^B(\eta_B)=Q_j(\eta_B)$. 
For $T=C$, by Lemma \ref{CharL} (1), we have 
$2R_j^C(t)=Q_j(t)+Q_j(-t)$.  Thus in both cases, 
we have 
$$
R_j^T(\eta_T)
=Q_j(\eta_T)
\equiv Q_j\left(x_i-\frac{m}2\right)=0
\pmod{\omega^T},
$$
where the last equality follows from the fact $x_i\in\mathcal V_j$.
Thus we established that 
$L_{\ell,m,i,j}^T(\bm{x})$ is divisible by $\omega^T$.

\medskip

\noindent(2)\quad 
\textit{Case with plus sign}:\quad
Set $\varphi=x_r+ x_s-m$.  Then we have 
\begin{equation*}
\begin{split} 
&L_{\ell,m,r,j}^T(\bm{x})+ L_{\ell,m,s,j}^T(\bm{x})
=
J_j^T\left(x_r-\dfrac{m-1}2;\bm x\right)
+
J_j^T\left(x_s-\dfrac{m-1}2;\bm x\right)
\\
&\quad
=
J_j^T\left(x_r-\dfrac{m-1}2;\bm x\right)
-
J_j^T\left(-x_s+\dfrac{m-1}2;\bm x\right)
\\
&\quad
\equiv
J_j^T\left(x_r-\dfrac{m}2+\dfrac12;\bm x\right)
-
J_j^T\left(x_r-\dfrac{m}2-\dfrac12;\bm x\right)
\pmod{\varphi}
\\
&\quad
=R_j^T\left(x_r-\dfrac{m}2\right)K_{\ell-1,m-1,0}^T
\left(x_r-\dfrac{m}2;\bm x\right).
\end{split}  
\end{equation*}
Since $x_r,x_s\in \mathcal V_j$, we see that 
$$Q_j\left(x_r-\frac{m}2\right)=0,\qquad
Q_j\left(-x_r+\frac{m}2\right)\equiv 
Q_j\left(x_s-\frac{m}2\right)=0 \pmod{\varphi}.$$
Thus, by Lemma \ref{CharL} (1), we have 
$R_j^T\left(x_r-\frac{m}2\right)\equiv 0\pmod{\varphi}$, 
which implies that 
$$\varphi\Bigm|\Bigl(L_{\ell,m,r,j}^T(\bm{x})+ L_{\ell,m,s,j}^T(\bm{x})\Bigr).$$

\noindent\textit{Case with minus sign}:\quad
Set $\psi=x_r- x_s-m$.  Then we have 
\begin{equation*}
\begin{split} 
&L_{\ell,m,r,j}^T(\bm{x})- L_{\ell,m,s,j}^T(\bm{x})
=
J_j^T\left(x_r-\dfrac{m-1}2;\bm x\right)
-
J_j^T\left(x_s-\dfrac{m-1}2;\bm x\right)
\\
&\quad
\equiv
J_j^T\left(x_s+\dfrac{m+1}2;\bm x\right)
-
J_j^T\left(x_s-\dfrac{m-1}2;\bm x\right)
\pmod{\psi}
\\
&\quad
=
\sum_{i=0}^{m-1}
R_j^T\left(x_s+\dfrac{m}2-i\right)
K_{\ell-1,m-1,0}^T
\left(x_s+\dfrac{m}2-i;\bm{x}\right).
\end{split}
\end{equation*}
We show that this sum is divisible by $\psi$.  
Note the following implications.
\begin{align*}
j\leq r
&\implies
j<s 
&&\implies
-x_s\in\mathcal V_j
\quad\implies\quad
Q_j\left(-x_s-\frac{m}2\right)=0,
\\
r<j
&\implies
m-x_r\in\mathcal V_j
&&\implies
Q_j\left(-x_s-\frac{m}2\right)\equiv
Q_j\left(m-x_r-\frac{m}2\right)=0\pmod{\psi}. 
\end{align*}
Thus in both cases, we have 
$\ds Q_j\left(-x_s-\frac{m}2\right)\equiv0\pmod{\psi}$.
On the other hand, as $x_r\in \mathcal V_j$, we have 
$\ds Q_j\left(x_s+\frac{m}2\right)\equiv
Q_j\left(x_r-\frac{m}2\right)=0\pmod{\psi}$.
By Lemma \ref{CharL} (1), it follows that 
$$R_j^T\left(x_s+\dfrac{m}2\right)\equiv0\pmod{\psi},$$
which makes the term with $i=0$ vanish.
For the remaining terms, 
remember that
$$
\prod_{h=1}^{\ell}
P\!\left(x_h-t,\frac m2-1\right)
\Bigm|
K_{\ell-1,m-1,0}^{T}(t;\mathbf x).
$$
Thus we have 
$$
K_{\ell-1,m-1,0}^T
\left(x_s+\dfrac{m}2-i;\bm{x}\right)=0
\qquad(1\leq i\leq m-1).
$$
Combining the above observations, we conclude that 
\begin{equation*}
\psi\Bigm|\Bigl(L_{\ell,m,r,j}^T(\bm{x})- L_{\ell,m,s,j}^T(\bm{x})\Bigr).
\qedhere
\end{equation*}
\end{proof}
\end{subsection}
\begin{subsection}{Construction of a basis for the Shi case.}
We define the derivations 
$\varsigma_{\ell,m,j}^T$ by the formula
$$
\widetilde{L}_{\ell,m,i,j}^T(\bm{x},z)=z^{2m\ell}L^T_{\ell,m,i,j}(\mathbf x/z),
\quad
\varsigma_{\ell,m,j}^T=
\sum_{i=1}^\ell \widetilde{L}_{\ell,m,i,j}^T(\bm{x},z)\partial_{x_i}
\qquad(1\leq j\leq \ell).
$$
The homogenizing degree $2m\ell$ is justified
by the observation below.  We have 
$$
\deg\left(
(\mathcal C_{\ell,m-1}^T)_{i,s}
(\mathcal A_{\ell,m}^T)_{s,j}
\right)
\leq
(2(m-1)\ell+2s-1)+(2\ell-2s+1)
=2m\ell
$$
for each $1\leq s\leq\ell$.  
Hence $\deg L_{\ell,m,i,j}^T\leq 2m\ell$.

\medskip

The following theorem describes the basis of 
$\operatorname{D}(c\shi(T_\ell,m))$ for $T=B,C$.
\begin{thm}\label{ShiT}
$\ds \{\delta_E\}\cup\left\{
\varsigma_{\ell,m,j}^T\mid 1\leq j\leq \ell\right\}$
gives a basis of $\operatorname{D}(c\shi(T_\ell,m))$ for $T=B,C$.
\end{thm}
\begin{proof}
First we show that 
$\varsigma_{\ell,m,j}^T\in \operatorname{D}(c\shi(T_\ell,m))$.
Note that 
$$
\varsigma_{\ell,m,j}^T
=
\sum_{s=1}^{\ell}
(\widetilde{\mathcal A}^T_{\ell,m})_{s,j}\,
\delta_{\ell,m-1,s-1}^T
\in \operatorname{D}(c\cat(T_\ell,m-1)),
$$
where we set
$
(\widetilde{\mathcal A}_{\ell,m}^{T})_{s,j}
=
z^{2\ell-2s+1}
(\mathcal A_{\ell,m}^{T})_{s,j}(\mathbf x/z)
$.  
Thus we have only to show that 
$\varsigma_{\ell,m,j}^T$ is logarithmic along the following hyperplanes
$$
x_i=mz \quad(T=B),\quad
2x_i=mz \quad(T=C),\quad
x_r\pm x_s=mz \quad(r<s),
$$
which boils down to the 
assertions proved in Proposition \ref{LpmL}.

\medskip

Next we set the Saito matrix $M^T$  by 
$$M^T
=
\begin{bmatrix}
\varsigma_{\ell,m,1}^T(x_1) & \dotsm &  \varsigma_{\ell,m,\ell}^T(x_1) & \delta_E(x_1) 
\\
\vdots & &  \vdots & \vdots
\\
\varsigma_{\ell,m,1}^T(x_\ell) & \dotsm &  \varsigma_{\ell,m,\ell}^T(x_\ell) & \delta_E(x_\ell) 
\\[0.3em]
\varsigma_{\ell,m,1}^T(z) & \dotsm &  \varsigma_{\ell,m,\ell}^T(z) & \delta_E(z) 
\end{bmatrix}
=
\begin{bmatrix}
 &  &   & x_1
\\
 & \widetilde{\mathcal S}_{\ell,m}^T &   & \vdots
\\
 &  &   & x_\ell
\\
0 & \dotsm &  0 & z
\end{bmatrix}.
$$
Since $\delta_E$ and $\varsigma_{\ell,m,j}^T$'s belong to 
$\operatorname{D}(c\shi(T_\ell,m))$, 
we see that $| M^T|=z 
\left| \widetilde{\mathcal S}_{\ell,m}^T\right|$ 
is divisible by $z\widetilde{\Phi}_{\ell,m}^T$. 
Since every entry of $\widetilde{\mathcal S}_{\ell,m}^T$
is zero or homogeneous of degree $2m\ell$, we have
$$
\deg \left| \widetilde{\mathcal S}_{\ell,m}^T\right|
\leq 2m\ell\cdot\ell=2m\ell^2
=(2m-1)\ell^2+\ell+\binom{\ell}2\cdot2
=\deg \widetilde{\Phi}^T_{\ell,m}.$$
It follows that 
$\left| \widetilde{\mathcal S}_{\ell,m}^T\right|
\in\bC \widetilde{\Phi}^T_{\ell,m}$. 
By Saito's criterion, we have only to show that 
$\left| \widetilde{\mathcal S}_{\ell,m}^T\right|\neq0$. 
Recall that 
$ {\mathcal S}_{\ell,m}^T= {\mathcal C}_{\ell,m-1}^T {\mathcal A}_{\ell,m}^T$ 
by definition, and 
$\left| {\mathcal C}_{\ell,m-1}^T\right|\neq0$ by Theorem \ref{CatT}.
Thus we have only to show 
$\left| {\mathcal A}_{\ell,m}^T\right|\neq0$.  
Recall that 
$\left({\mathcal A}^T_{\ell,m}\right)_{i,j}=
\mathsf e_{2\ell-2i+1}(\mathcal V_j\mid\bm{\mu}^T)$
and that 
$$
\prod_{h=1}^{\ell}(x_h-t)
\prod_{h=1}^{j-1}(m-x_h-t)
\prod_{h=j+1}^{\ell}(-x_h-t)
=\sum_{s=0}^{2\ell-1}
\mathsf e_{2\ell-1-s}(\mathcal V_j\mid\bm{\mu}^T)
\prod_{a=0}^{s-1}(\mu_a^T-t).
$$
Taking the highest degree part, we obtain 
$$
(x_j-t)
\prod_{h\neq j}(t^2-x_h^2)
=\sum_{s=0}^{2\ell-1}
{\tt l\!t}\left(
\mathsf e_{2\ell-1-s}(\mathcal V_j\mid\bm{\mu}^T)
\right)
(-1)^st^s.
$$
Comparing the coefficients of $t^{2i-2}$ on both sides, we obtain 
\begin{equation}\label{ttA}
x_j
\prod_{h\neq j}(t-x_h^2)
=\sum_{i=1}^\ell 
{\tt l\!t}
\left(
\left({\mathcal A}^T_{\ell,m}\right)_{i,j}
\right)
\,t^{i-1}.
\end{equation}
Set $(\ell\times\ell)$ matrices 
${\tt l\!t}\left({\mathcal A}^T_{\ell,m}\right)$ 
and $W$ by 
$$
{\tt l\!t}\left({\mathcal A}^T_{\ell,m}\right)
=\left[
{\tt l\!t}\left(\left({\mathcal A}^T_{\ell,m}\right)_{i,j}\right)
\right]_{1\leq i,j\leq\ell},
\quad
W=\left[x_i^{2(j-1)}\right]_{1\leq i,j\leq \ell}.
$$
Then we see that 
$$
W\,{\tt l\!t}\left({\mathcal A}^T_{\ell,m}\right)
=\left[x_j\prod_{h\neq j}(x_i^2-x_h^2)
\right]_{1\leq i,j\leq \ell},
$$
which is diagonal. 
Taking determinants on both sides, we obtain that 
$$\left|{\tt l\!t}\left({\mathcal A}^T_{\ell,m}\right)\right| 
=\prod_{j=1}^{\ell}x_j\prod_{1\leq s< t\leq\ell}(x_s^2-x_t^2).$$
Since each entry in the $i$-th row of
${\tt l\!t}\left({\mathcal A}^T_{\ell,m}\right)$
is homogeneous of degree $2\ell-2i+1$, we have 
$${\tt l\!t}\left(\left|\mathcal A_{\ell,m}^T\right|\right)=
\left|{\tt l\!t}\left({\mathcal A}^T_{\ell,m}\right)\right| 
\neq 0.$$
Thus we conclude 
$\left|\mathcal A_{\ell,m}^T\right|\neq0$, 
which completes the proof.
\end{proof}
\begin{rem}
The following identity follows immediately from
Theorems \ref{CatT} and \ref{ShiT} and Saito's
criterion by comparing the highest degree
homogeneous parts.
\[
\left|
\mathcal A_{\ell,m}^T
\right|
=
\prod_{i=1}^{\ell}
\left(x_i-\frac{m}{2}-\eta_T\right)
\prod_{1\leq i<j\leq\ell}
\left(
(x_i-m)^2-x_j^2
\right)
.
\]
\end{rem}
\end{subsection}

\begin{subsection}{Explicit expression for $\bm{ L_{\ell,m,i,j}^T}$}
Here we give an explicit description of $L_{\ell,m,i,j}^T$, 
or equivalently,  an explicit description of $\varsigma_{\ell,m,j}^T$. 

\medskip

For $1\leq  i,j\leq \ell$, we define a 
$\left(2\ell-1\right)$-element set $\mathcal W_{j}^1$, 
a $2(m-1)(\ell-1)$-element set $\mathcal W_{i}^2$ and 
an infinite sequence $\bm{\chi}^T$ for $T=B,C$ as follows.
\begin{equation*}
\begin{split}
\mathcal W_{j}^1&=
\mathcal V_{j}-\frac{m}2=
\left\{x_h-\frac{m}2\mid 1\leq h\leq \ell\right\}
\sqcup\left\{\frac{m}2-x_h\mid 1\leq h<j\right\}
\sqcup\left\{-\frac{m}2-x_h\mid j<h\leq\ell\right\},
\\
\mathcal W_{i}^2&=
\left\{
x_h+k-\frac{m}{2},\ 
-x_h-k+\frac{m}{2}
\mid
h\neq i,\ 1\leq k< m
\right\},
\\
\bm{\chi}^T&=\left(
(-1)^j\left({\eta_T}+\left\lceil \frac{j}2\right\rceil\right)
 \right)_{j=0,1,\dotsc}
\qquad(T=B,C).
\end{split} 
\end{equation*}
\begin{prop}\label{ExplicitShi}
We have the following description of $L^T_{\ell,m,i,j}$.
\begin{equation*}
\begin{split}
L^T_{\ell,m,i,j}(\bm{x})&=
\frac{(-1)^{(\ell-1)(m-1)}}{2m}
P\left(x_i,\frac{m-1}{2}-\eta_T\right)\times
\\
&\quad
\sum_{s=0}^{(\ell-1)m}
\mathsf e_{2(\ell-1)m-2s+1}\left(
\mathcal W_{j}^1
\sqcup
\mathcal W_{i}^2
\mid\boldsymbol\chi^T
\right)
\frac{P\left(
x_i,s+\frac{m}2-1+\eta_T\right)}{\binom{m+s-\frac12}{m}}.
 \end{split} 
\end{equation*}
\end{prop}
\begin{proof}
We use the notation introduced in \S\ref{propertyL}.  
Set 
$N=(\ell-1)(m-1)$ and 
\[
M_i(t)=\prod_{1\leq h\leq\ell, h\neq i}
P\left(x_h-t,\frac{m-2}{2}\right)P\left(x_h+t,\frac{m-2}{2}\right).
\]
Then we have 
\begin{equation*}
\prod_{w\in\mathcal W_{j}^1}(w-t)
=Q_j(t),
\quad
\prod_{w\in\mathcal W_{i}^2}(w-t)
=(-1)^NM_i(t).
\end{equation*}
Denote the odd part of 
$(-1)^N(t+\eta_T)Q_j(t)M_i(t)$ 
by $U_2$.  
By Lemma \ref{CharL} (1), 
$U_1=tR_j^T(t)$ is the odd part of $(t+\eta_T)Q_j(t)$.  
As $M_i(t)$ is even, we have 
$$U_2=(-1)^NtR_j^T(t)M_i(t).$$
Denote 
$\mathcal W_{i,j}
=
\mathcal W_{j}^1
\sqcup
\mathcal W_{i}^2$.
By Lemma \ref{FracSymm}, we have 
\begin{equation*}
(-1)^NQ_j(t)M_i(t)
=\prod_{w\in\mathcal W_{i,j}}(w-t)
=\sum_{s=0}^{2(\ell -1)m+1}
\mathsf e_{2(\ell -1)m+1-s}
(\mathcal W_{i,j}\mid\boldsymbol\chi^T)
N_s\left(\bm\chi^T,t\right).
\end{equation*}
Observe that 
\begin{equation*}
\begin{split}
(t+\eta_T) N_{2k-1}(\bm\chi^T,t)
&=
-\prod_{r=0}^{k-1}
\bigl(t^2-(\eta_T+r)^2\bigr)
=
-\frac{P(t,\eta_T+k-1)}{P(t,\eta_T-1)},
\\
 N_{2k}(\bm\chi^T,t)
&=
-(t+\eta_T+k)
N_{2k-1}(\bm\chi^T,t).
\end{split}  
\end{equation*}
It implies that 
only even $s$ terms in 
$(-1)^NQ_j(t)M_i(t)$
contribute to $U_2$.
Therefore we have 
\begin{equation}\label{NRT}
\begin{split}
(-1)^NR_j^T(t)M_i(t)
&=
\sum_{s=0}^{(\ell-1)m}
\mathsf e_{2(\ell-1)m-2s+1}
(\mathcal W_{i,j}\mid\boldsymbol\chi^T)
\frac{P(t,\eta_T+s-1)}{P(t,\eta_T-1)}.
\end{split}
\end{equation}
Recall that 
\begin{equation}\label{KTX}
\begin{split}
K^T_{\ell-1,m-1,0}(t;\bm x)
&=t\,
\frac{P(t,\eta_T-1)}{P\left(t,\eta_T-\frac12\right)}
\prod_{h=1}^{\ell}
P\left(x_h-t,\frac{m-2}{2}\right)
P\left(x_h+t,\frac{m-2}{2}\right)
\\
&
=
M_i(t)\,K^T_{0,m-1,0}(t;x_i).
\end{split} 
\end{equation}
Since $\ds 
\dfrac{P(t,\eta_T+s-1)}{P(t,\eta_T-1)}
K_{0,m-1,0}^T(t;x_i)
=K_{0,m-1,s}^T(t;x_i)$,
(\ref{NRT}) and (\ref{KTX}) imply
$$
R_j^T(t)K^T_{\ell-1,m-1,0}(t;\boldsymbol x)
=
(-1)^N
\sum_{s=0}^{(\ell-1)m}
\mathsf e_{2(\ell-1)m-2s+1}
(\mathcal W_{i,j}\mid\boldsymbol\chi^T)
K^T_{0,m-1,s}(t;x_i).
$$
As both sides of the above equation are even, 
we take their discrete primitives. 
\[
J_j^T(t;\boldsymbol x)
=
(-1)^N
\sum_{s=0}^{(\ell-1)m}
\mathsf e_{2(\ell-1)m-2s+1}
(\mathcal W_{i,j}\mid\boldsymbol\chi^T)
F^T_{0,m-1,s}(t;x_i).
\]
Evaluating at $t=x_i-(m-1)/2$ and applying
Lemma~\ref{CharL} (2), we obtain 
\[
L^T_{\ell,m,i,j}(\boldsymbol x)
=
(-1)^N
\sum_{s=0}^{(\ell-1)m}
\mathsf e_{2(\ell-1)m-2s+1}
(\mathcal W_{i,j}\mid\boldsymbol\chi^T)
H^T_{0,m-1,s}(x_i;\emptyset).
\]
Finally, by Proposition \ref{ExplicitCat}, we have 
\[
H^T_{0,m-1,s}(x_i;\emptyset)
=
\frac{
P\left(x_i,\frac{m-1}{2}-\eta_T\right)
P\left(x_i,s+\frac m2-1+\eta_T\right)
}{
2m\binom{m+s-\frac12}{m}
},
\]
which implies the asserted equation.  
\end{proof}
\end{subsection}
\begin{subsection}{Comparison with the earlier basis for the Shi case.}
The following proposition shows that 
the basis of $\operatorname{D}(c\shi(B_\ell,m))$ 
given in this article is the same as the basis
given in \cite{Wang26} 
up to nonzero constant multiples.
More precisely, 
the Euler derivation is common to both bases, 
while each of the remaining derivations is 
$(-1)^{\ell(m+1)}$ times its counterpart in \cite{Wang26}.
\begin{prop}\label{ComparisonWang}
Let $\Theta_j^{(m)}$ $(1\leq j\leq\ell)$ be the derivations
defined in Wang \cite{Wang26}.
Then, for $\ell\geq2$ and $m\geq1$, we have
\[
\Theta_j^{(m)}
=(-1)^{\ell(m+1)}\varsigma_{\ell,m,j}^{B}
\qquad(1\leq j\leq\ell).
\]
\end{prop}

\begin{proof}
Set
\[
D_0^T=\left\{\theta\in\operatorname{D}(c\shi(T_\ell,m))
\mid\theta(z)=0\right\}
\qquad(T=B,C).
\]
For $\theta\in D_0^T$, we denote by $\overline{\theta}$
the coefficientwise restriction of $\theta$ to $z=0$.
First we show that
\begin{equation}\label{varsigmamod}
\overline{\Theta}_j^{(m)}
=(-1)^{\ell(m+1)}\overline{\varsigma}_{\ell,m,j}^{B}
\qquad(1\leq j\leq\ell).
\end{equation}
By Theorem 3.6 of \cite{Wang26}, we have
\[
\overline{\Theta}_j^{(m)}
=x_j\sum_{i=1}^\ell
\left(\int_0^{x_i}\prod_{h=1}^\ell
(t^2-x_h^2)^{m-\delta_{hj}}\,dt\right)\partial_{x_i}.
\]
On the other hand, for both $T=B,C$,
taking the homogeneous part of degree $2m\ell$ of
$\mathcal S_{\ell,m}^T
=\mathcal C_{\ell,m-1}^T\mathcal A_{\ell,m}^T$
and using \eqref{ttH} and \eqref{ttA}, we obtain
\begin{equation*}
\overline{\varsigma}_{\ell,m,j}^T(x_i)
=\int_0^{x_i}x_j\prod_{h\ne j}(t^2-x_h^2)
\prod_{h=1}^{\ell}(x_h^2-t^2)^{m-1}\,dt
=(-1)^{\ell(m+1)}x_j\int_0^{x_i}
\prod_{h=1}^{\ell}(t^2-x_h^2)^{m-\delta_{hj}}\,dt.
\end{equation*}
Taking $T=B$ gives \eqref{varsigmamod}.

It remains to show that the restriction to $z=0$
is injective on the homogeneous component of degree
$2m\ell$ of $D_0^T$.
Let $\theta\in D_0^T$ be homogeneous of degree
$2m\ell$ with $\overline{\theta}=0$.
Since $z$ is relatively prime to every defining
linear form other than $z$ itself,
we have $z^{-1}\theta\in D_0^T$.
By Theorem \ref{ShiT}, $D_0^T$ has a homogeneous
basis of degree $2m\ell$.
Hence its homogeneous component of degree $2m\ell-1$
is zero, so that $z^{-1}\theta=0$,
which proves the injectivity.
The assertion now follows from \eqref{varsigmamod}.
\end{proof}

\begin{rem}
\item[(1)]
Combining Propositions \ref{ExplicitShi} and
\ref{ComparisonWang}, we obtain a non-recursive
explicit formula for each of Wang's derivations
$\Theta_j^{(m)}$ in terms of Newton interpolation.
\item[(2)]
For $T=B,C$, let $W$ be the Weyl group.  
Let $\psi_1,\dotsc,\psi_\ell$ be Suyama's
$\mathrm{SRB}^{-}$ in Proposition 5.5 of
\cite{Suyama26}.
The integral formula in the proof of
Proposition \ref{ComparisonWang} shows that
$F:e_j\mapsto\overline{\varsigma}_{\ell,m,j}^T$
is equivariant under signed permutations,
where $e_1,\dotsc,e_\ell$ are the standard basis vectors.
Thus $F$ and $G:\alpha_i\mapsto\overline{\psi}_i$
are $W$-isomorphisms from the reflection representation
onto the degree $2m\ell$ component of
$D(\mathcal A,2m)$, where $\mathcal A$ is the Coxeter
arrangement and $\alpha_i$ are the simple roots.
By Schur's lemma, $G=cF$ for some $c\in\mathbb C^\times$.
Since $\alpha_i=e_i-e_{i+1}$ for $i<\ell$ and
$\alpha_\ell=d_Te_\ell$ with $d_B=1$ and $d_C=2$,
the injectivity of restriction proved above yields
\[
\psi_i=c(\varsigma_{\ell,m,i}^T-\varsigma_{\ell,m,i+1}^T)\quad(1\leq i<\ell),
\qquad
\psi_\ell=cd_T\varsigma_{\ell,m,\ell}^T.
\]
\end{rem}
\end{subsection}
\end{section}
\begin{section}*{AI disclosure}
We used ChatGPT (OpenAI) to assist in exploring
mathematical identities, refining
proofs, checking computations, and improving
the exposition of this paper.
More precisely, we had obtained the formula for
the Catalan case in the form given in Proposition \ref{originalC}
before using ChatGPT.
Experimentation with ChatGPT was instrumental in
discovering the formula for the Shi case and
in expressing the bases in terms of Newton
interpolation.
All mathematical arguments and results have been
independently verified by the authors, who take
full responsibility for the content of this paper.

\end{section}
\begin{section}*{Acknowledgements}
We thank M. Yoshinaga for suggesting that we investigate 
the generators of the extended Catalan arrangement of 
type $C_\ell$.  
We thank T. Nozawa for many helpful discussions and 
reading the manuscript carefully.  
The first author is partially supported by 
JSPS KAKENHI Grant Number 24K06656 and by the Nitto Foundation.
The first author also thanks the Research Institute for Mathematical Sciences, 
Kyoto University, for their hospitality, where part of this work was done.  
\end{section}

\end{document}